\documentclass[pdflatex,sn-mathphys-num]{sn-jnl}

\usepackage{graphicx}%
\usepackage{multirow}%
\usepackage{amsmath,amssymb,amsfonts,bm}%
\usepackage{amsthm}%
\usepackage{mathrsfs}%
\usepackage[title]{appendix}%
\usepackage{xcolor}%
\usepackage{textcomp}%
\usepackage{manyfoot}%
\usepackage{booktabs}%
\usepackage{algorithm}%
\usepackage{algorithmicx}%
\usepackage{algpseudocode}%
\usepackage{listings}%
\usepackage{mathtools}%
\usepackage{enumerate}

\theoremstyle{thmstyleone}%
\newtheorem{theorem}{Theorem}[section]%
\newtheorem{cor}[theorem]{Corollary}
\newtheorem{proposition}[theorem]{Proposition}%
\newtheorem{lemma}[theorem]{Lemma}

\theoremstyle{thmstyletwo}%

\theoremstyle{thmstylethree}%

\begin{document}

\title[Traveling waves in chemotaxis toward resources]{General conditions for traveling wave formation and morphology in cell populations with chemotaxis toward consumable resources}

\author[1]{\fnm{Zexu} \sur{Li}}\email{zexu.li.b7@elms.hokudai.ac.jp}

\author[2]{\fnm{Madoka} \sur{Nakayama}}\email{nakayama.m.08bb@m.isct.ac.jp}

\author[3]{\fnm{Changwook} \sur{Yoon}}\email{chwyoon@cnu.ac.kr}

\author*[1]{\fnm{Sohei} \sur{Tasaki}}\email{tasaki@math.sci.hokudai.ac.jp}

\affil[1]{\orgdiv{Department of Mathematics, Faculty of Science}, \orgname{Hokkaido University}, \orgaddress{\street{Kita 10, Nishi 8, Kita-ku}, \city{Sapporo}, \postcode{0600810}, \state{Hokkaido}, \country{Japan}}}

\affil[2]{\orgdiv{Institute for Liberal Arts}, \orgname{Institute of Science Tokyo}, \orgaddress{\street{2-8-1 Konodai}, \city{Ichikawa}, \postcode{2720827}, \state{Chiba}, \country{Japan}}}

\affil[3]{\orgdiv{Department of Mathematics Education}, \orgname{Chungnam National University}, \orgaddress{\postcode{34134}, \state{Daejeon}, \country{Republic of Korea}}}

\abstract{
The directed motility of microorganisms toward available resources is fundamental for population maintenance. While chemotaxis toward consumable resources often results in visible rings or bands, such morphological features are neither necessary nor sufficient conditions for chemotactic behavior. We analyze a nonlinear reaction-diffusion system with generalized interaction terms to establish the rigorous conditions for traveling-wave existence, propagation speed, and morphology. Unlike previous studies limited to specific functional forms, our framework incorporates generalized responses, significantly broadening its biological applicability. By combining transformations using center manifold theory with the construction of positively invariant regions, we prove the existence conditions for heteroclinic orbits in the phase space. Our analysis gives a necessary lower bound and a sufficient threshold for the existence of traveling waves, expressed in terms of the motility, chemotactic sensitivity, and nutrient consumption functions. Furthermore, we derive sufficient conditions for cell density profiles to exhibit either monotonicity or peak patterns, providing mathematical insights into the emergence of spatial structures. These findings enable the inference of intrinsic biological functions from the macroscopic morphology of growing populations, offering a multilevel analytical framework that bridges individual cell dynamics and collective patterns.
}


\maketitle

\section{Introduction}\label{sec1}
Bacterial chemotaxis---the phenomenon where cells migrate in response to concentration gradients of attractants or repellents---has been studied since the late 19th century. 
Quantitative assays characterizing bacterial chemotaxis and collective population behaviors, such as the formation of distinct bands and rings, were pioneered by Adler \cite{Adler1966,Adler1969}. 
Theoretical investigations of these chemotactic populations began with the seminal modeling work of Keller and Segel \cite{Keller1971Model,Keller1971Traveling}. 
Specifically, in the context of consumable resources (e.g., nutrients), the collective migration of organisms---where they generate their own local gradients and move along them---was analyzed under the assumption of zero nutrient diffusion \cite{Keller1971Traveling}. 
This classic work elegantly demonstrated that the sharp chemotactic bands observed experimentally by Adler could be mathematically captured as traveling wave solutions. Furthermore, building on theoretical studies of chemotaxis in cellular slime molds \cite{Keller1970}, the self-aggregation signal model (commonly referred to as the Keller--Segel model) was established, solidifying the foundational framework for mathematical modeling of pattern formation in bacterial populations. 

Building on this foundation, extensive modeling and rigorous mathematical analyses have sought to identify the structural conditions that guarantee the existence of such propagating waves. As comprehensively reviewed by Horstmann \cite{Horstmann2003} and Wang \cite{Wang2013}, a central mathematical challenge in the classic Keller--Segel system is its inherent tendency to exhibit finite-time blow-up. Preventing such singularities to sustain stable, localized patterns like traveling waves requires careful regulation of the system's nonlinearities. Even in the absence of population reproduction, pure cellular motility dynamics can drive the emergence of traveling wave phenomena. To investigate this mechanism, Horstmann and Stevens \cite{Horstmann2004} proposed a constructive framework showing that specific functional combinations of chemotactic sensitivity, signal production, and degradation terms guarantee the existence of one-dimensional traveling wave and pulse solutions. In a broader modeling context, Tindall et al. \cite{Tindall2008} summarized extensive efforts to identify constitutive laws that best capture experimental observations, including linear, logarithmic, and receptor-based laws.

Beyond establishing existence, characterizing the morphology of traveling wavefronts has emerged as a central focus, revealing how chemotaxis and specific biological mechanisms dictate the shape of the propagating front. While factors such as logistic growth or carrying capacity constraints can balance chemotactic aggregation to ensure global boundedness \cite{Nadin2008,Narla2021} without necessarily altering the asymptotic spreading speed \cite{Salako2019}, incorporating specific kinetic mechanisms can drastically alter wavefront structure \cite{Tasaki2017a,Tasaki2017b}. For instance, Painter and Hillen \cite{Painter2002} demonstrated that introducing density-dependent regulatory mechanisms---such as a switch from chemoattraction to chemorepulsion at high cell densities---induces a distinct cell density peak at the front of the advancing wave. Expanding on this, Li and Wang \cite{Li2021} showed that in density-suppressed motility models, the convexity of the motility function fundamentally dictates whether the wavefront is monotonic or oscillatory, directly linking these non-monotonic profiles to the macroscopic ring-like patterns observed in bacterial swarming. More recently, Song and Wang \cite{Song2026} revealed that incorporating a strong Allee effect further enriches this morphological landscape: as density-suppressed sensitivity increases, an initially monotonic wave profile develops a sequence of secondary ``wave peaks,'' reflecting complex competitive and inhibitory dynamics trailing the advancing front. 

From a mechanistic perspective, Kim et al. \cite{Kim2023,Kim2023a} made a significant breakthrough by deriving a chemotaxis model with nonlinear diffusion from a mesoscopic system of active and inactive cells. They demonstrated that the singular limit of bacterial switching dynamics yields a macroscopic equation characterized by density-dependent motility. Subsequent numerical investigations by Lee \cite{Lee2023} on this model confirmed the stability of these traveling waves and highlighted distinct profile features, such as density overshoots driven by the flux function's dependence on nutrient levels. However, their analytical treatment of traveling wave solutions was restricted to specific linear proliferation and nonlinear diffusion. In their formulation, the bacterial flux relative to the nutrient gradient is dispersive, which differs fundamentally from the explicit positive chemotactic sensitivity and the generalized proliferation functions analyzed in the present work.

Biologically, bacterial responses are complex and adaptive, rarely adhering strictly to simple algebraic laws across all environmental regimes. Therefore, establishing wave existence under general, abstract conditions is crucial for understanding the biological robustness of chemotactic band formation. In this paper, we address this challenge by establishing the existence of traveling wave solutions for a chemotaxis model featuring generalized, abstract functions for diffusion $D_B(N)$, chemotactic sensitivity $\chi(N)$, and growth $g(N)$. In contrast to previous studies restricted to specific constitutive forms, we analyze these nonlinearities within a unified mathematical framework. Through a detailed phase-plane analysis, we identify two characteristic wave speeds, $c^*$ and $\widetilde{c}$, and derive sufficient conditions for the existence of wavefronts. Significantly, our application of center manifold theory extends beyond a mere proof of existence; it enables a quantitative analysis of both the wave speed and the profile shape, allowing for a rigorous characterization of the decay behavior and monotonicity of the bacterial density near equilibrium points. In other words, our framework yields high-precision predictions of colony expansion rates---regardless of whether chemotaxis is active---while also enabling the quantitative estimation of the growth front's shape, thereby providing deeper theoretical insights into the formation of chemotactic bands and rings.

This paper is organized as follows. In Section~\ref{sec2}, we formulate the problem: we transform a general mathematical model that includes chemotaxis toward consumable resources into a traveling-wave system. In Section~\ref{sec3}, we establish the existence conditions for the traveling wave and derive conditions regarding the wave speed. In Section~\ref{sec4}, we analyze the shape of the traveling wave and present sufficient conditions for the wave profile to be either monotonically decreasing or non-monotonic. Finally, in Section~\ref{sec5}, we provide an overview of the results. In particular, we discuss their interpretation in the context of chemotaxis assays in microbiology and outline future directions for analytical research.


\section{Model formulation}\label{sec2}
A general partial differential equation model describing a cell population exhibiting chemotaxis toward consumable resources is given by
\begin{equation*}\label{general PDE model}
\begin{cases}
\dfrac{\partial B}{\partial t} = \nabla \cdot \left( D_B (N) \nabla B - \chi(N) B \nabla N \right) + \delta g(N)B, \\[3mm]
\dfrac{\partial N}{\partial t} = D_N \Delta N - g(N)B,
\end{cases}
\end{equation*}
where $B=B(x,t) \ge 0$ denotes the bacterial density and $N=N(x,t) \ge 0$ represents the nutrient concentration. The function $D_B=D_B(N)$ denotes the nutrient-dependent diffusion coefficient, and $\chi =\chi(N)$ represents the chemotactic sensitivity coefficient. The function $g=g(N)$ models the consumption rate of the nutrient, and the parameter $\delta > 0$ represents the cell yield (proliferation) rate.

Following classic analytical studies starting with Keller and Segel \cite{Keller1971Traveling}, we set $D_N = 0$. Focusing on one-dimensional spatial domains, the primary partial differential equation system analyzed in this paper is
\begin{equation} \label{main-eq}
\begin{cases}
\dfrac{\partial B}{\partial t}=\dfrac{\partial}{\partial x}\left( D_{B}(N) \dfrac{\partial B}{\partial x} - \chi(N) B\dfrac{\partial N}{\partial x} \right) + \delta g(N) B & \text{in}\quad\mathbb{R}\times(0,\infty), \\[3mm]
\dfrac{\partial N}{\partial t} = -g(N) B & \text{in}\quad \mathbb{R}\times(0,\infty),
\end{cases}
\end{equation}
under the constitutive assumptions:
\begin{equation} \label{A1}
\begin{cases}
D_B \in C^2 \left( [0,\infty) \right), \quad \chi \in C^1 \left( [0,\infty) \right), \quad g \in C^2 \left( [0,\infty) \right), \\
D_B (0) = 0, \quad  D_B (N) > 0 \quad \text{for } N > 0, \\
g(0) = 0, \quad  g(N) > 0 \quad \text{for } N > 0.
\end{cases}
\end{equation}
Throughout this paper, assumption \eqref{A1} is always imposed.

To investigate traveling wave solutions of system \eqref{main-eq}, we introduce the moving coordinate frame
\begin{equation*}\label{moving coordinate}
    \xi \coloneqq x - ct,
\end{equation*}
where $c > 0$ represents the constant wave speed. We seek traveling wave solutions of the form $B(x, t) = \widetilde{B}(\xi)$ and $N(x, t) = \widetilde{N}(\xi)$.
Substituting these forms into \eqref{main-eq}, we obtain the following system of ordinary differential equations. For notational convenience, we drop the tildes hereafter:
\begin{equation}\label{1d-twp}
\begin{cases}
-cB' = \left[ D_B(N) B' - \chi(N) B N' \right]' + \delta g(N)B & \text{in } \mathbb{R},\\[3mm]
-cN' = -g(N)B & \text{in } \mathbb{R},
\end{cases}
\end{equation}
where the prime notation $(')$ denotes differentiation with respect to $\xi$, ${d}/{d}\xi$. 
We consider non-trivial traveling wave solutions satisfying the boundary conditions
\begin{equation} \label{BC}
    B(\xi) \to B_{\pm} \ge 0, \quad N(\xi) \to N_{\pm} \ge 0, \quad B'(\xi) \to 0, \quad N'(\xi) \to 0 \quad \text{as } \xi \to \pm\infty.
\end{equation}

\section{Existence of traveling waves}\label{sec3}

\subsection{Mathematical preliminaries}\label{sec3.1}
In the boundary conditions \eqref{BC}, we formally allow $N_{\pm} \ge 0$. However, to construct a non-trivial traveling wave solution connecting an unconsumed state ($N_+ > 0$) to a fully depleted state, we must ensure that the nutrient concentration remains strictly positive for all finite spatial locations. The following lemma confirms that strict positivity of $N(\xi)$ is a direct consequence of $N_+ > 0$.

\begin{lemma}\label{lem:positivity_N}
Let $(B, N) = (B(\xi ),N(\xi ))$ be a classical solution to system \eqref{1d-twp}--\eqref{BC}. 
If $N_+ > 0$, then $N(\xi) > 0$ for all $\xi \in \mathbb{R}$, and 
\[
(B_- , N_- ) = (\delta N_+ , 0) , \quad 
(B_+ , N_+ ) = (0,N_+ ) . 
\]
\end{lemma}

\begin{proof}
Suppose that $N( \xi_0 ) =0$ for some $\xi_0 \in {\mathbb R}$. 
Since $g$ is locally Lipschitz and $g(0)=0$, the scalar equation $N' = \frac{g(N)}{c} B(\xi )$ admits the identically zero solution. 
Uniqueness then implies $N \equiv 0$ on ${\mathbb R}$, contradicting $N_+ > 0$. 

From the second equation of \eqref{1d-twp}, $N' = \frac{1}{c}g(N)B > 0$ whenever $B > 0$, implying that $N$ is strictly increasing with $N_+ > 0$ and $g(N_+) > 0$. Since $N' \to 0$ as $\xi \to +\infty$, we deduce that $B_+ = 0$.

Integrating the first equation of \eqref{1d-twp} over $(-\infty, +\infty)$ yields:
\[
-c (B_+ - B_-) = \left. D_B(N)B' \right|_{-\infty}^{+\infty} - \left. \chi(N)BN' \right|_{-\infty}^{+\infty} + \delta c (N_+ - N_-),
\]
which simplifies to $B_- = \delta (N_+ - N_-) > 0$. As $N' \to 0$ at $\xi \to -\infty$, we have $g(N_-)B_- = 0$, implying $g(N_-) = 0$. Under assumption \eqref{A1}, this requires $N_- = 0$, and consequently $B_- = \delta N_+$.
\end{proof}

To facilitate phase-plane analysis, we introduce a transformed variable $U$ and a desingularized coordinate $z$:
\begin{equation} \label{transformation}
    U(\xi) \coloneqq D_B(N(\xi)) B(\xi), 
\end{equation}
\begin{equation} \label{new var z}
\dfrac{{d} z}{{d}\xi} = \frac{1}{D_B(N(\xi))}. 
\end{equation}

\begin{proposition}
Let $(B, N) = (B(\xi ),N(\xi ))$ be a solution to \eqref{1d-twp}--\eqref{BC} with $N_{+} > 0$. Under the transformation \eqref{transformation}--\eqref{new var z}, the system is recast into the autonomous system:
\begin{equation} \label{main ODE}
\begin{cases}
 \dfrac{{d} N}{{d} z} = F(N,U) & \text{\rm in } \mathbb{R}, \\[3mm] 
 \dfrac{{d} U}{{d} z} = G(N,U) & \text{\rm in } \mathbb{R}
\end{cases}
\end{equation}
with
\begin{align*}
\lim_{z\rightarrow -\infty} \left( N(z),U(z) \right)  = (0,0), \quad 
\lim_{z\rightarrow +\infty} \left( N(z),U(z) \right) = \left( N_+, 0 \right) , 
\end{align*}
where 
\begin{align*}
 F(N,U) &= \frac{1}{c} g(N) U , \\
 G(N,U) &= -cU + \left[ D'_{B}(N) + \chi(N) \right] \frac{g(N)}{c D_B(N)} U^2 + \delta c(N_+ - N)D_B(N) . 
\end{align*}
\end{proposition}

\begin{proof}
Using the identity $(D_B(N)B')' = (D_B(N)B)'' - ((D_B(N))'B)'$, we integrate the first equation of \eqref{1d-twp} over $[\xi, +\infty)$ to obtain:
\begin{equation} \label{int of ODE}
    c B = -\left( D_B(N) B \right)' + D'_{B}(N) N' B + \chi(N)B N' + \delta c (N_{+} - N).
\end{equation}
Substituting $B = U/D_B$ into \eqref{int of ODE} and rearranging terms yields:
\[
U' = -cB + \left[ D'_{B}(N) + \chi(N) \right] B N' + \delta c(N_+ - N).
\]
Multiplying this by $D_B(N)$ and changing variables via \eqref{new var z} yields system \eqref{main ODE}.
\end{proof}

Now, the existence of traveling waves for the original partial differential equations \eqref{main-eq} is mathematically equivalent to finding specific bounded trajectories in the $(N, U)$ phase plane.
In the remainder of this section, we assume that the following limit exists:
\begin{equation}\label{Q0}
\lim_{N \rightarrow 0+} \left[ D'_{B}(N) + \chi(N) \right] \dfrac{g(N)}{D_B(N)} =: Q_0 \in {\mathbb R}.
\end{equation}
For brevity, we define $Q(N)$ by:
\begin{equation*}
Q(N) \coloneqq
\begin{cases}
\left[ D'_{B}(N) + \chi(N) \right] \dfrac{g(N)}{D_B(N)} & \text{\rm for } N>0, \\[3mm] 
Q_0 & \text{\rm for } N=0,
\end{cases}
\end{equation*}
and assume that:
\begin{equation}\label{QinC2}
Q \in C^2\left( [0,\infty) \right) . 
\end{equation}
The assumptions \eqref{Q0}--\eqref{QinC2} ensure that the transformed vector field is sufficiently regular near $N=0$, where $D_B (0)=0$. They are used in the center manifold analysis below. These conditions hold, for example, when $D_B (N) = \kappa N$, $g(N)= N / (1 + aN)$ with $\kappa > 0$ and $a \geq 0$, and $\chi \in C^2\left( [0,\infty) \right)$. 
Here, $D_B$ can be non-monotonic; for example, $D_B (N) = \dfrac{\kappa N}{1 + bN^2}$ with $b>0$ is acceptable.

\subsection{Stability analysis}\label{sec3.2}
We analyze the local stability behavior of the equilibria via their Jacobian matrices. 
To determine the critical points where $F(N,U) = 0$ and $G(N,U) = 0$, we note from $F(N,U) = \frac{1}{c}g(N)U = 0$ that either $N = 0$ or $U = 0$. 
If $U = 0$, setting $G(N,0) = \delta c (N_{+} - N) D_{B}(N) = 0$ yields $D_{B}(N) = 0$ or $N = N_+$. Thus, we find two critical points, $E_{0} = (0, 0)$ and $E_{1} = (N_{+}, 0)$, corresponding to $(B, N) = (\delta N_+, 0)$ and $(B, N) = (0, N_+)$ in the original formulation.
(Note that if $Q_0 \neq 0$, a third critical point $E_2 = (0, c^2/Q_0)$ exists when $N=0$; however, it does not satisfy transformation \eqref{transformation} and is physically irrelevant here.)

Let $\bm{J}(E) =  \begin{pmatrix} F_N & F_U \\ G_N & G_U \end{pmatrix}(E)$ denote the Jacobian matrix evaluated at an equilibrium $E$. 
The partial derivatives composing $\bm{J}(E)$ at $E=(N,U)$ are:
\begin{align*}
\dfrac{\partial F}{\partial N} &= \frac{1}{c} g'(N) U, &
\dfrac{\partial F}{\partial U} &= \frac{1}{c} g(N),  \\ 
\dfrac{\partial G}{\partial N} &= \dfrac{1}{c} Q'(N) U^2 +\delta c \left[ -D_{B}(N) + (N_{+} - N) D_{B}'(N) \right], &
\dfrac{\partial G}{\partial U} &= -c + \dfrac{2Q(N)}{c} U.
\end{align*}

\begin{lemma}
Assume \eqref{Q0}--\eqref{QinC2}. 
The equilibrium $E_1 = (N_{+}, 0)$ of \eqref{main ODE} is hyperbolic and asymptotically stable. 
Moreover, if $c \ge c^*$ where 
\[ 
c^* \coloneqq 2\sqrt{\delta D_B(N_{+}) g(N_{+})}, 
\]
$E_1$ is a stable node. If $c < c^*$, then $E_1$ is a stable focus. 
\end{lemma}

\begin{proof}
At equilibrium $E_{1} = (N_+, 0)$, the Jacobian matrix reduces to:
\[
\bm{J}(E_{1}) = 
\begin{pmatrix}
0 & \dfrac{1}{c} g(N_{+}) \\[2mm]
-\delta c D_B(N_{+}) & -c
\end{pmatrix}.
\]
Solving the characteristic equation $\lambda^2 + c\lambda +\delta D_B(N_{+}) g(N_{+}) = 0$ yields the eigenvalues:
\[
\lambda_{\pm} = \frac{-c \pm \sqrt{c^{2} - 4\delta D_B(N_{+}) g(N_{+})}}{2},
\]
with corresponding eigenvectors $\left( \dfrac{g(N_{+})}{c \lambda_{\pm}} , 1 \right)^{T}$. Since $\mathrm{Re}(\lambda_\pm) < 0$, $E_{1}$ is asymptotically stable. 
If $c\ge c^*$, the eigenvalues are real, so $E_1$ is a stable node; 
if $c< c^*$, the eigenvalues are complex, so $E_1$ is a stable focus. 
\end{proof}

For the center manifold analysis at $E_0$, we impose the structural condition:
\begin{equation} \label{Ag}
\begin{cases}
D_B'(0) \neq 0, \\
\text{or} \\
D_B'(0) = 0, \quad D_B''(0) \neq 0, \quad \text{with } D_B, \, g, \, Q \in C^3 \left( [0,\infty) \right).
\end{cases}
\end{equation}
By assumption \eqref{A1}, $D_B'(0) \ge 0$. Hence, $D_B'(0) \neq 0$ implies $D_B'(0) > 0$, and similarly $D_B'(0) = 0$ with $D_B''(0) \neq 0$ implies $D_B''(0) > 0$.

\begin{lemma}\label{center manifold}
Assume \eqref{Q0}--\eqref{QinC2} and \eqref{Ag}. The equilibrium $E_0 = (0,0)$ of \eqref{main ODE} is nonhyperbolic and unstable. 
\end{lemma}

\begin{proof}
At $E_{0} = (0,0)$, the Jacobian matrix is:
\[
\bm{J}(E_{0}) = 
\begin{pmatrix}
0 & 0 \\
c \delta D'_{B}(0)N_{+} & -c
\end{pmatrix},
\]
yielding eigenvalues $0$ and $-c$ with corresponding eigenvectors $(1, \delta D'_{B}(0)N_{+})^{T}$ and $(0,1)^{T}$. 
Because $\bm{J}(E_{0})$ has a zero eigenvalue, we apply center manifold theory near $E_0$.
Introducing the linear transformation $V \coloneqq U - \delta D_B'(0)N_+ N$ puts the linear part into Jordan canonical form:
\begin{gather*}\label{NVsystem}
\begin{split}
\dot{N} &= \dfrac{1}{c}g(N)U = \dfrac{1}{c} g(N) \left(V + \delta D'_{B}(0)N_{+}N\right), \\
\dot{V} &= \dfrac{Q(N)}{c} \left( V + \delta D'_{B}(0)N_{+} N \right)^2  -\left(c + \dfrac{\delta D'_B(0) N_{+} g(N)}{c}\right)\left( V + \delta D'_{B}(0)N_{+} N \right) \\
&\quad + \delta c (N_{+} - N) D_B(N),
\end{split}
\end{gather*}
where the dot notation $(\, \dot{}\, )$ denotes differentiation with respect to $z$, ${d}/{d}z$. 
In $(N, V)$ coordinates, the Jacobian matrix at $E_0 =(0,0)$ becomes $\operatorname{diag}(0, -c)$.
By the center manifold theorem \cite{Carr2012}, the local center manifold is parametrized as $V = h(N) = O(N^2)$ with $h(0) = h'(0) = 0$.

If $D_B'(0) > 0$, $U = \delta D'_{B}(0)N_{+} N + O(N^2)$, yielding:
\[
\dot{N}= \dfrac{1}{c} g(N)\left( \delta D'_{B}(0)N_{+} N + O(N^2) \right) > 0 \quad \text{for } N > 0 \text{ small}.
\]
If $D_B'(0) = 0$ and $D_B''(0) > 0$, the center manifold expansion expands as $V = h(N) = a_2 N^2 + O(N^3)$.
Matching coefficients of $N^2$ in the invariance equation $\dot{V} = h'(N)\dot{N}$ yields:
\[
a_{2} = \dfrac{\delta N_{+} D_{B}''(0)}{2} > 0.
\]
Thus, $\dot{N} = \dfrac{a_2}{c} g(N)\left( N^2 + O(N^3) \right) > 0$ for small $N > 0$. 
In both cases, the trajectory on $W^c(E_0)$ leaves $E_0=(0,0)$ and enters the interior of the positive quadrant as $z$ increases from $-\infty$. 
\end{proof}

\subsection{Phase plane analysis}\label{sec3.3}
To establish the global existence of a heteroclinic orbit connecting $E_0(0,0)$ to $E_1(N_+,0)$, we construct a positively invariant region $S_m$:
\begin{equation}\label{S}
\begin{split}
S_m &\coloneqq \left\{ (N,U) \mid 0 \leq U \leq \psi_m (N), \; 0 \le N \le N_+ \right\} , \\
\psi_m (N) &\coloneqq m D_B (N) \left( N_+ - N \right) ,
\end{split}
\end{equation}
where $m>0$ is a constant. We define the threshold speed:
\begin{equation}\label{ctilde}
\widetilde{c} \coloneqq 2\sqrt{\delta \max_{N\in [0,N_+ ]} \left[ g(N) \left\{ D_{B}(N) + \chi(N)(N_{+} - N)\right\} \right]} . 
\end{equation}
Note that evaluating the argument at $N = N_+$ gives $\widetilde{c} \ge 2\sqrt{\delta g(N_{+}) D_{B}(N_{+})} = c^*$.

Furthermore, previous studies (e.g., \cite{Kim2023}) often focused on regimes where random motility is monotonically non-decreasing ($D_B'(N) \ge 0$), nutrient consumption is non-decreasing ($g'(N) \ge 0$), and chemotaxis is non-positive ($\chi(N) \le 0$ and $\chi'(N) \le 0$). In such cases, since $\chi(N)(N_+ - N) \le 0$ for $N \in [0, N_+]$, it follows that 
\begin{equation*} 
\widetilde{c} \le 2\sqrt{\delta \max_{N\in [0,N_+]} \left[ g(N) D_{B}(N) \right]} = 2\sqrt{\delta g(N_+) D_B(N_+)} = c^*, 
\end{equation*} 
which implies $\widetilde{c} = c^*$. Consequently, the results presented in this paper naturally encompass the wave speed criteria derived in previous studies \cite{Kim2023}. 
Furthermore, it is suggested that the propagation speed of the traveling wave does not depend on the strength of negative chemotaxis.

\begin{lemma} \label{pir}
Assume $c \geq \widetilde{c}$. Then $S_{2\delta}$ is a positively invariant region for system \eqref{main ODE}.
\end{lemma}

\begin{proof}
In $S_m$, $\dot{N} = \frac{1}{c}g(N)U > 0$ for $U>0, N>0$. Along $U=0$, $\dot{U} = \delta c (N_+ - N) D_B(N) > 0$, so the flow points strictly into $S_m$.
Along the upper boundary curve $U=\psi_m(N)$, we define $\Psi(N,U)\coloneqq\psi_m(N)-U$. Using \eqref{S}, we compute
\begin{align*}
&\quad\ \dot{\Psi}|_{U=\psi_m(N)}\\
&=\left.\left(\psi_m'(N)\frac{g(N)}{c}U+cU-\frac{[D_B'(N)+\chi(N)]g(N)}{cD_B(N)}U^2-\delta c(N_+-N)D_B(N)\right)\right|_{U=\psi_m(N)}\\
&=cD_B(N)(N_+-N)\left[m-\delta-\frac{g(N)}{c^2}\left\{D_B(N)+\chi(N)(N_+-N)\right\}m^2\right].
\end{align*}
Thus, the condition $\dot{\Psi}|_{U=\psi_m(N)}\geq0$ for $0<N<N_+$ is equivalent to 
\[
\dfrac{g(N)}{c^2} \left\{ D_B(N) + \chi (N) (N_+ - N ) \right\} m^2 - m + \delta \le 0.
\]
We now choose $m=2\delta$. Since $c\geq\widetilde c$, it follows from \eqref{ctilde} that
\[
\dfrac{g(N)}{c^2} \left\{ D_B(N) + \chi (N) (N_+ - N ) \right\} \le \dfrac{1}{4\delta} 
\]
which implies 
\[
\dfrac{g(N)}{c^2} \left\{ D_B(N) + \chi (N) (N_+ - N ) \right\} (2\delta )^2 - (2\delta ) + \delta \le 0. 
\]
\end{proof}


Having established the existence of a heteroclinic orbit in the transformed phase plane, we are now ready to state the main existence result for traveling wave solutions of the original partial differential equation system.

\begin{theorem}\label{th:existence}
Assume \eqref{Q0}--\eqref{QinC2} and \eqref{Ag}. For any wave speed $c \geq \widetilde{c}$, system \eqref{main-eq}--\eqref{BC} admits a classical traveling wave solution.
\end{theorem}

\begin{proof}
\begin{description}
\item[(i) Construction of the heteroclinic connection.] 
Let $(N,U)=(N(z),U(z))$ be the trajectory leaving $E_0$ along the local center manifold in Lemma~\ref{center manifold}. 
Since $U / D_B(N) \rightarrow \delta N_+$ as $N\rightarrow 0+$, this trajectory enters $S_{2\delta}$ for sufficiently small $N>0$. 
By Lemma~\ref{pir}, it remains in this region. 
Since $\dot{N}>0$, periodic orbits are excluded, and the Poincar\'{e}--Bendixson theorem implies that the $\omega$-limit set contains an equilibrium point. Since $N(z)$ is strictly increasing and positive, $E_0$ cannot belong to the $\omega$-limit set. Thus, this set contains $E_1$, and the monotonicity of $N$ together with the definition of $S_{2\delta}$ implies that $(N(z),U(z))\to E_1$ as $z\to+\infty$. Therefore, this trajectory connects $E_0$ and $E_1$.

\item[(ii) Recovery of the original traveling wave coordinate.] 
It remains to verify that the change of variables recovers a traveling wave defined for all $\xi \in {\mathbb R}$. 
Since $B=U / D_B (N)$, we have
\[
\dfrac{d\xi}{dN} = \dfrac{c}{g(N)B(N)} . 
\]
As $N \rightarrow 0+$, we know that $B(N) \rightarrow \delta N_+$. 
Since $g(0) =0$ and $g$ is locally Lipschitz, we have $g(N) \leq CN$ near zero, which implies that $\xi \rightarrow -\infty$. 
On the other hand, $D_B(N) \rightarrow D_B (N_+) > 0$ as $z \rightarrow + \infty$. 
Since $d\xi / dz = D_B(N)$, we obtain $\xi \rightarrow + \infty$. 
Consequently, the heteroclinic orbit gives a traveling wave defined on the whole real line.
\end{description}
\end{proof}

\section{Shape of traveling waves}\label{sec4}

\subsection{Asymptotic behavior at negative infinity}\label{sec4.1}
We derive an explicit asymptotic relation between $B$ and $N$ near $\xi \to -\infty$. Rescaling time via \eqref{new var z} in equation \eqref{int of ODE} gives:
\begin{equation}\label{NBsystem}
\begin{cases}
\dot{N} = \dfrac{1}{c} g(N) D_B(N) B & \text{in } \mathbb{R},\\[3mm]
\dot{B} = \dfrac{\chi(N)g(N)}{c} B^2 - cB + \delta c(N_+ - N) & \text{in } \mathbb{R}.
\end{cases}
\end{equation}

\begin{lemma}\label{lem:left-equilibrium}
System \eqref{NBsystem} admits the equilibrium $(N,B) = (0,\delta N_+)$. The Jacobian matrix $\bm{J}|_{(0,\delta N_+)}$ has eigenvalues $0$ and $-c$, and it admits a one-dimensional local center manifold parametrization near $N=0$:
\begin{equation*}\label{appro around (0,0)}
\begin{split}
B &= \delta N_+ + \left( \frac{\delta^2N_+^2}{c^2} \left( \chi g \right)'(0)-\delta \right)N + O(N^2), \\[1.5mm]
\dot{N} &= \frac{\delta N_+}{c}\,g'(0)D_B'(0)N^2 + O(N^3). 
\end{split}
\end{equation*}
\end{lemma}

\begin{proof}
Direct evaluation shows $(0, \delta N_+)$ is an equilibrium with Jacobian:
\[
\bm{J}\Big|_{(0,\delta N_+)} =
\begin{pmatrix}
0 & 0\\[2mm]
\dfrac{\delta^2N_+^2\chi(0)g'(0)}{c}-\delta c & -c  
\end{pmatrix},
\]
yielding characteristic roots $\lambda_1 = 0$ and $\lambda_2 = -c$.

Representing the local center manifold as $B = h(N) = a_0 + a_1 N + O(N^2)$ with $a_0 = \delta N_+$, we substitute $B = h(N)$ into $\dot{B} = h'(N)\dot{N}$ and match coefficients of $N$. Evaluating $\dot{B}$ via \eqref{NBsystem} yields:
\[
\dot{B} = c(\delta N_+ - a_0) + c\left( \frac{a_0^2}{c^2}\left( \chi g \right)'(0) - \delta - a_1 \right)N + O(N^2).
\]
Comparing this with $h'(N)\dot{N} = O(N^2)$ confirms $a_0 = \delta N_+$ and 
$a_1 = \dfrac{\delta^2 N_+^2}{c^2} \left( \chi g \right)'(0) - \delta$.
\end{proof}

\subsection{Wave profile}\label{sec4.2}

The following theorem demonstrates that in the absence of chemotaxis ($\chi \equiv 0$) or when chemotaxis is chemorepellent ($\chi \le 0$), traveling wavefronts are strictly monotonic. Consequently, non-monotonic profiles---such as bands and rings---serve as a sufficient indicator for positive chemoattraction.

\begin{theorem}\label{monotonicity of B}
Let $(B, N)$ be a classical traveling wave solution to \eqref{main-eq}--\eqref{BC}. If
\begin{equation}\label{gen-nonpositive chemotaxis}
\left( \chi g \right)' (N) \le 0 \quad \text{for all } N \in [0, N_+],
\end{equation}
then the profile $B=B(\xi)$ is strictly monotonically decreasing.
\end{theorem}

\begin{cor}\label{monotonicityc of B}
Let $(B, N)$ be a classical traveling wave solution to \eqref{main-eq}--\eqref{BC}. If
\begin{equation*}\label{nonpositive trophotaxis}
\chi(N) \le 0, \quad \chi'(N) \le 0,  \quad g'(N) \ge 0 \quad \text{for all } N \in [0, N_+],
\end{equation*}
then the profile $B=B(\xi)$ is strictly monotonically decreasing.
\end{cor}

\begin{proof}
Since $B\geq0$, if $B(\xi_0)=0$ for some $\xi_0\in\mathbb{R}$, then $B'(\xi_0)=0$. The integrated traveling wave equation gives $N(\xi_0)=N_+$, and ODE uniqueness implies that $(B,N)\equiv(0,N_+)$, contradicting nontriviality. Thus, $B(\xi)>0$ for all $\xi\in\mathbb{R}$. 
From the first equation of \eqref{1d-twp}, we have $\left(D_B(N) B' - \chi(N) B N' + c B\right)' + \delta g(N) B = 0$.
At any critical point $\xi$ where $B' (\xi) = 0$, evaluating $D_B(N)B''$ yields:
\begin{equation}\label{eq: B''}
\begin{split}
D_{B}(N) B'' &= \chi'(N) B N'^2 + \dfrac{1}{c} \chi(N) B^2 g'(N) N' - \delta g(N) B \\
&= g(N)B \left[ \dfrac{B^2}{c^2} (\chi g)' (N) - \delta \right] .
\end{split}
\end{equation}
Under condition \eqref{gen-nonpositive chemotaxis}, the right-hand side of \eqref{eq: B''} is non-positive, with $-\delta g(N) B < 0$, ensuring $B''(\xi ) < 0$. Thus, any critical point of $B=B(\xi)$ must be a strict local maximum (peak); local minima (troughs) cannot exist.

Furthermore, Lemma \ref{lem:left-equilibrium} indicates that near $\xi \to -\infty$ (where $N \to 0$), the initial linear slope 
$a_1 = \frac{\delta^2 N_+^2}{c^2} \left( \chi g \right)'(0) - \delta < 0$.
under $(\chi g )' \le 0$, meaning $B(\xi)$ decreases monotonically away from $\xi \to -\infty$.
If $B(\xi)$ were non-monotonic, it would require at least one local minimum prior to a local maximum, contradicting $B'' < 0$ at all stationary points. Hence, $B=B(\xi)$ must be strictly monotonically decreasing across $\mathbb{R}$.
\end{proof}

\begin{theorem}\label{non-monotonicity2 of B}
Let $(B, N)$ be a classical traveling wave solution to \eqref{main-eq}--\eqref{BC} with wave speed $c$ satisfying:
\begin{equation*}\label{non-mono1-cond1}
\delta N_+^2 \left( \chi  g\right)'(0) > c^2 . 
\end{equation*}
Then the profile $B=B(\xi)$ is strictly increasing near $\xi = -\infty$, and is therefore non-monotonic.
\end{theorem}

\begin{cor}\label{non-monotonicity2c of B}
Assume \eqref{Q0}--\eqref{QinC2} and \eqref{Ag}. 
If 
\begin{equation*}\label{non-mono-cond}
N_+^2 \left( \chi g \right)'(0) > 4 \max_{N \in [0,N_+]} \left[ g(N) \left\{ D_{B}(N) + \chi(N)(N_{+} - N) \right\} \right], 
\end{equation*}
then there exists a classical traveling wave solution $(B, N)$ to \eqref{main-eq}--\eqref{BC} whose profile $B=B(\xi)$ is non-monotonic, increasing near $\xi = -\infty$.
\end{cor}

\textit{Example}: Consider a constant positive chemotactic sensitivity 
\[
\chi(N) = \chi_0 > 0
\]
with 
\[
D_B(N) \le \chi_0 N , \quad D_B'(0) > 0, \quad 
g(N) = \dfrac{N}{1 + \frac{a}{N_+} N} , \quad a>3 . 
\]
Here, $D_B$ can be set to, for example, $D_B(N) = \kappa N$ or $D_B(N) = \frac{\kappa N}{1 + bN^2}$ with $0< \kappa \le \chi_0$, $b>0$. 
This choice satisfies Corollary \ref{non-monotonicity2c of B}, demonstrating that non-monotonic spatial patterns emerge when growth kinetics saturate sufficiently rapidly and chemotactic attraction dominates random motility.

\section{Discussion}\label{sec5}
We have established the existence and morphological characteristics of traveling wave solutions for a broad class of nonlinear reaction-diffusion systems governing bacterial chemotaxis and nutrient consumption. By transforming the underlying partial differential equations into a planar dynamical system, we proved that propagating wave profiles correspond to heteroclinic orbits connecting two biologically meaningful equilibria: a fully depleted state $(B,N)=(\delta N_+ , 0)$ and an uninvaded nutrient-rich state $(B,N)=(0, N_+ )$.

Whereas classic theoretical works typically rely on specific functional forms (such as linear diffusion or standard logistic kinetics), our framework incorporates generalized abstract functional forms for diffusion $D_B= D_B(N)$, chemotactic sensitivity $\chi = \chi(N)$, and growth $g=g(N)$. By establishing wave existence under minimal structural assumptions, our results offer a unified analytical foundation that applies flexibly to diverse biological systems without requiring bespoke re-derivations for each empirical rate law.

A primary biological insight of this work concerns the interpretation of macroscopic colony assays (e.g., soft agar chemotaxis assays). 
Theorem~\ref{monotonicity of B} proves that when $(\chi  g)' \le 0$, the wave profile is strictly monotonic---for example, when the target chemical substance is always a useful nutritional resource regardless of its quantity ($g' \ge 0$), and there is no chemotaxis toward that target ($\chi \equiv 0$) or in the typical case where chemotaxis is negative ($\chi \le 0$ and $\chi ' \le 0$). Therefore, assuming boundary effects can be neglected, the emergence of non-monotonic spatial patterns---such as distinct rings or bands---supports the conventional interpretation that such structures provide strong evidence for positive chemotaxis toward the resource. On the other hand, since a violation of $(\chi  g)' \le 0$ does not strictly guarantee positive chemotaxis, caution is still warranted when interpreting the results of chemotaxis assays. 
Conversely, Corollary \ref{non-monotonicity2c of B} demonstrates that positive chemotaxis induces non-monotonic pulse patterns when chemoattraction significantly outweighs random cell dispersal and growth kinetics exhibit strong saturation. Importantly, however, ring formation is not a necessary condition for positive chemotaxis; even when chemoattraction is active, moderate chemotactic strength or low initial nutrient levels may yield purely monotonic fronts. Thus, an absence of visible rings does not imply an absence of chemotactic sensitivity.

Several promising directions remain for future research. First, while we have established wave existence, the asymptotic stability of these generalized wavefronts under time-dependent partial differential equation dynamics remains an open question, requiring weighted energy estimates or spectral analysis tailored to generalized nonlinearities. Second, extending this one-dimensional analysis to two- or three-dimensional domains (e.g., radially symmetric expanding rings within the culture medium) would bridge the gap toward quantitative comparison with planar laboratory assays. Finally, rigorously analyzing the singular perturbation limit $D_N \rightarrow 0+$ would provide a valuable mathematical justification for neglecting small nutrient diffusion in traveling wave regimes.

\bmhead{Acknowledgements}

This work was supported by JSPS KAKENHI, Grant Number 23K03225 (M.N.), 26K06907 (M.N.), 23K03208 (S.T.). 
This work was also supported by the Basic Science Research Program through the National Research Foundation of Korea (NRF), funded by the Ministry of Education (NRF-RS-2023-00247816) (C.Y.). 

\section*{Declarations}

\bmhead{Conflict of interest}

The authors have no conflict of interest to declare.

\bibliographystyle{sn-vancouver} 

\end{document}